\documentclass[11pt]{article}
\usepackage[utf8]{inputenc}
\usepackage[T1]{fontenc}
\usepackage{amsmath,amssymb}
\usepackage{bm}
\usepackage{graphicx}
\usepackage{booktabs}
\usepackage[margin=1in]{geometry}
\usepackage{hyperref}
\usepackage{cleveref}
\usepackage{enumitem}
\usepackage{caption}

\hypersetup{colorlinks=true,linkcolor=blue,citecolor=blue,urlcolor=blue}
\expandafter\def\expandafter\UrlBreaks\expandafter{\UrlBreaks\do\_}

\newcommand{\Om}{\Omega}
\newcommand{\Gam}{\Gamma}
\newcommand{\bx}{\bm{x}}
\newcommand{\bc}{\bm{c}}
\newcommand{\bv}{\bm{v}}
\newcommand{\bz}{\bm{z}}
\newcommand{\bd}{\bm{d}}
\newcommand{\bb}{\bm{b}}
\newcommand{\bff}{\bm{f}}
\newcommand{\br}{\bm{r}}
\newcommand{\bg}{\bm{g}}
\newcommand{\blam}{\bm{\lambda}}
\newcommand{\bsig}{\bm{\sigma}}
\newcommand{\Lcal}{\mathcal{L}}
\newcommand{\bn}{\bm{n}}
\newcommand{\Ccal}{\mathcal{C}}
\newcommand{\Jcal}{\mathcal{J}}
\newcommand{\Zcal}{\mathcal{Z}}
\newcommand{\Rbb}{\mathbb{R}}
\newcommand{\grad}{\nabla}
\newcommand{\dvg}{\operatorname{div}}
\newcommand{\inner}[2]{\left\langle #1,\, #2 \right\rangle}
\newcommand{\norm}[1]{\left\lVert #1 \right\rVert}
\newcommand{\abs}[1]{\left\lvert #1 \right\rvert}

\begin{document}

\title{Adjoint-Based Initialization for Multiple-Source Identification
in Advection--Diffusion Systems
\thanks{This work is partially supported by the Office of Naval Research under Award No. N00014-24-1-2147, the
National Science Foundation under Grant DMS-2408877, the Air Force Office of Scientific Research under Award No.
FA9550-22-1-0248.}}

\author{%
  Harbir Antil\thanks{Center for Mathematics and Artificial Intelligence
  and Department of Mathematical Sciences, George Mason University,
  Fairfax, Virginia 22030
  (\texttt{hantil@gmu.edu}, \texttt{ajain34@gmu.edu}).}\;,
  \;
  Facundo N.\ Airaudo\thanks{Los Alamos National Laboratory, Los Alamos,
  New Mexico 87545 (\texttt{fairaudo@lanl.gov}).}\;,
  \;
  Animesh Jain\footnotemark[2]
}

\date{}

\maketitle

\vspace{-1.0cm}

\begin{abstract}
We study the recovery of a prescribed number of stationary Gaussian sources
of known width from concentration measurements in transient
advection--diffusion systems, with potential applications to
airborne pathogen source identification. To address the nonconvex dependence
on source locations, we develop an adjoint-based initialization strategy for
subsequent optimization of source centers and amplitudes.
Numerical experiments in an urban domain and a
hospital room demonstrate the effectiveness of the initialization,
with comparisons against random starts and tests using noisy observations
generated on a finer mesh.
\end{abstract}

\section{Introduction}\label{sec:intro}

\begin{figure}[htbp]
  \centering
  \includegraphics[width=0.7\textwidth]%
    {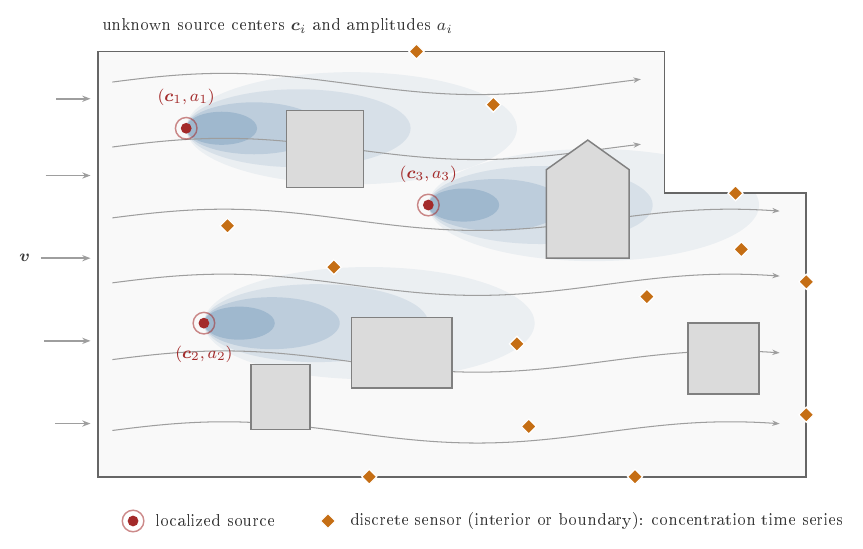}
  \caption{Source centers $\bc_i$, amplitudes $a_i$, and discrete sensors
  in an obstructed transport domain with flow $\bv$.}
  \label{fig:schematic}
\end{figure}

Determining where a substance was released, and how strongly, from a limited
number of concentration measurements is an inverse problem in
environmental and industrial transport. Typical instances are the attribution of
an airborne contaminant released in a city or hospital room, the localization
of a spill upstream of water-quality monitoring stations, and the detection of emissions
at an industrial site
\cite{hutchinson2017review,lohner2021aerosol,keats2007bayesian,akcelik2003variational}.
In each case the released quantity is carried by a moving medium and spread by
diffusion, and the available sensors record only an indirect, spatially
incomplete footprint of the release. In this paper we study the identification
of a prescribed number $m$ of localized sources in a transient
advection--diffusion system posed on a domain $\Omega \subset \mathbb{R}^d$
with $d \in \{2,3\}$.
We write the source term as
\begin{equation}\label{eq:intro-source}
  S(\bx) \;=\; \sum_{i=1}^{m} a_i\,\psi\big(\bx-\bc_i\big),
\end{equation}
where $\psi$ is a Gaussian profile of fixed, known width, and seek the centers
$\bc_1,\dots,\bc_m$ and the peak amplitudes $a_1,\dots,a_m$, collected in the
control vector $\bz$. The concentration is observed as time series at a finite
set of discrete sensors, which may lie in the interior of the fluid region or on
the outer boundary (\Cref{fig:schematic}).

For fixed centers, the forward map is linear in the amplitudes, and the
least-squares objective is convex quadratic. Optimizing the centers makes the
joint problem generally nonconvex and local optimization sensitive to its
starting point. Sparse observations can also make distinct source
configurations difficult to distinguish.

The formulation also admits an actuator-placement interpretation. Replacing
measured data with a desired concentration response gives a problem of choosing
where to place localized actuators and how strongly to operate them over a
prescribed time horizon. Related biomedical applications arise in airborne
pathogen transport, which L\"ohner and Antil \cite{lohner2021aerosol} describe
using an advection--diffusion model for dilute concentrations. This setting
motivates both the identification of localized pathogen emissions from
measurements and the placement of contamination-removal devices in healthcare
environments. The latter is a potential extension requiring an appropriate
removal model that preserves nonnegative concentrations. The aim would be to
achieve the desired response within the observation window, rather than only
at steady state.

As a first step toward the identification question in such settings,
\Cref{sec:room-results} asks whether fixed sensors in a
two-dimensional hospital room, with a ventilation arrangement adapted from
\cite{lohner2020viral}, can identify which two of three bed bays contain
stationary tracer releases. Eight wall sensors identified the occupied bays in
all three cases tested, with clean and noisy data.
\subsection{Related work}\label{sec:intro-related}

Inverse source problems for advection--diffusion equations have been studied
from several directions. Adjoint-based variational formulations have been used for source inversion in convective--diffusive contaminant
transport at large scale \cite{akcelik2003variational}. We refer to
\cite{HAntil_DPKouri_MDLacasse_DRidzal_2018a,hinze2009optimization} for the general framework of PDE-constrained
optimization and adjoint computation. Adjoint methods have also been used to
recover initial data consisting of finitely many point masses in
diffusion--advection equations from an observation of the final state
\cite{monge2020sparse}.

A second line of work avoids a fixed parameterization by seeking the unknown as
a Radon measure and penalizing its total variation, which keeps the problem
convex. Total-variation regularization in measure spaces promotes sparse
solutions. This is the setting of measure-space regularization for linear
inverse problems \cite{bredies2013inverse} and of the corresponding parabolic
optimal control problems \cite{casas2013parabolic}. The identification of
sparse initial data in parabolic equations is studied in
\cite{leykekhman2020sparse}. Under suitable structural assumptions, the optimal
initial measure has finite support, and error estimates are available for the
recovered locations and weights.

The work closest to ours is \cite{mattuschka2026sparse}. They relax
the unknown finite superposition of localized sources to a nonnegative measure,
add a total-variation penalty, and solve the resulting convex problem by the
Primal--Dual-Active-Point Strategy (PDAP). The number of sources is not
prescribed but emerges from the regularization. Their PDAP iteration inserts new
locations and updates amplitudes without jointly optimizing the existing source
centers.
Here, we instead prescribe the source count and width and minimize an
unregularized weighted least-squares misfit over continuous centers and bounded
amplitudes. Our focus is a sensitivity-based initialization strategy for this
nonconvex problem.

Mamonov and Tsai \cite{mamonov2013point} identify point sources in
nonlinear advection--diffusion--reaction systems using a forward--adjoint
iteration. Their initialization places sources sequentially by maximizing
an imaging functional, keeping previously selected locations fixed
\cite[Algorithm~3]{mamonov2013point}. Our initialization
(\Cref{sec:sensinit}) also places sources sequentially, but uses adjoint
sensitivities to screen candidate locations and retains several partial
configurations. During this search, we refine the previously placed
centers and jointly fit all amplitudes before selecting a configuration
for local optimization.\\
The paper is organized as follows. \Cref{sec:forward} states the forward model,
the source representation, the observation operators, and the inverse problem.
\Cref{sec:reconstruction} describes the finite-element discretization, the
discrete adjoint, the sensitivity-based initialization, and the local
optimization. \Cref{sec:numerics} reports the numerical experiments, and
\Cref{sec:conclusions} discusses the results and concludes.
\Cref{sec:gradcheck} verifies the discrete gradient, and \Cref{app:repro}
gives the code repository and reproducibility details.

\section{Problem Formulation}\label{sec:forward}

\subsection{Transport equation and known inputs}\label{sec:adv-diff}

Let $\Om\subset\Rbb^d$, with $d\in\{2,3\}$, be a bounded domain with sufficiently smooth boundary. Over the observation window
$(0,T]$ the concentration $u(\bx,t)$ of the transported scalar solves
\begin{subequations}
\begin{equation}\label{eq:pde}
  \partial_t u - \dvg\!\big(\kappa\,\grad u\big)
  +\ \bv\cdot\grad u
  = S_\rho(\bx;\bz)
  \qquad \text{in } \Om\times(0,T],
\end{equation}
with initial and boundary conditions given by
\begin{align}
  u(\bx,0) &= 0 \qquad \text{in } \Om, \label{eq:ic}\\
  u &= 0 \qquad \text{on } \Gam_D\times(0,T], \label{eq:bc-dirichlet}\\
  \kappa\,\grad u\cdot\bn &= 0 \qquad \text{on } \Gam_N\times(0,T],
  \label{eq:bc-neumann}
\end{align}
\end{subequations}
where $\bn$ is the outward unit normal and $\Gam=\partial\Om$ consists of
Dirichlet and Neumann parts, with $\Gam_D\cap\Gam_N=\varnothing$ and
$\overline{\Gam_D\cup\Gam_N}=\Gam$. Building walls belong to $\Gam_N$ and
satisfy the homogeneous Neumann condition \cref{eq:bc-neumann} for the
concentration.

\begin{figure}[tb]
  \centering
  \includegraphics[width=0.8\textwidth]{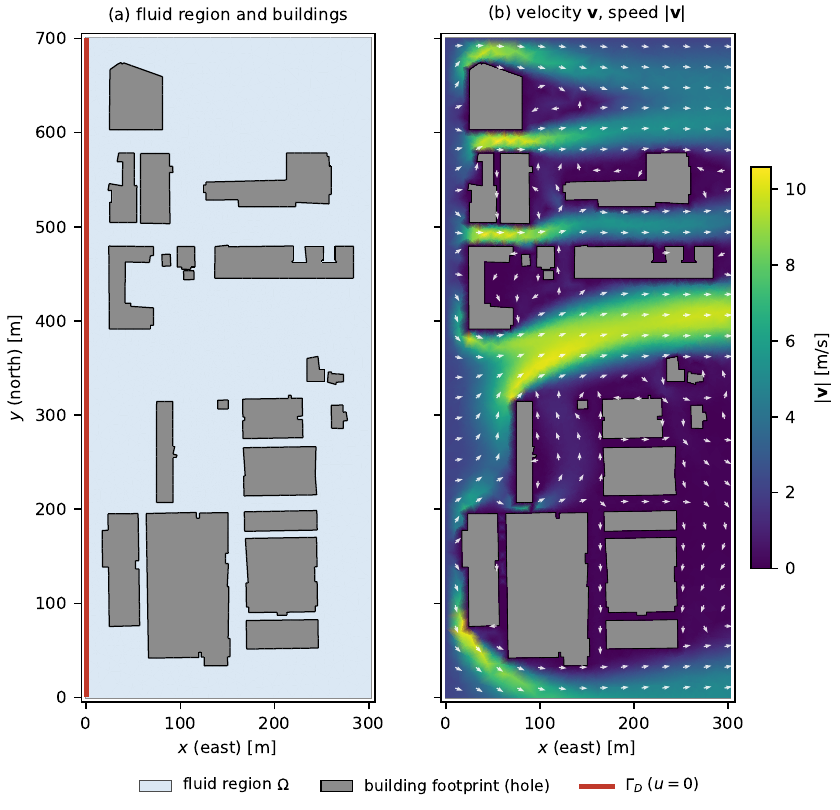}
  \caption{Navy Yard computational domain. (a) Fluid region $\Om$, building
  footprints and Dirichlet boundary $\Gam_D$. (b) Prescribed steady velocity
  $\bv$.}
  \label{fig:domain}
\end{figure}

The diffusivity $\kappa>0$ and the divergence-free velocity
$\bv\in L^\infty(\Om)^d$ are known. The velocity is obtained from a steady
incompressible Navier--Stokes solve on $\Om$, see \Cref{fig:domain}b and
\Cref{sec:app1-geometry} for the urban example.

Except for the hospital-room experiment of \Cref{sec:room-results}, the
numerical experiments use the domain shown in \Cref{fig:domain}, a
rectangle of about $300\,\mathrm{m}$ by $700\,\mathrm{m}$ in the Navy Yard
neighborhood of Washington, DC, with origin at its south-west corner, $x$ east
and $y$ north. District of Columbia building footprints (CC BY 4.0)
\cite{dcocto_footprints}, cleaned for mesh generation, are removed from the
rectangle, leaving the streets and open space $\Om$ (\Cref{fig:domain}a). The
Dirichlet boundary $\Gam_D$ is the west side, and all other boundaries form
$\Gam_N$. \Cref{fig:domain}b shows the steady velocity $\bv$ computed on this
geometry (\Cref{sec:app1-geometry}), with speed in color and unit arrows for
direction.

\subsection{Gaussian source model}\label{sec:source-model}

We prescribe the number $m$ of sources and represent each by a Gaussian of
known width parameter $\rho>0$, centered at $\bc_i\in\Rbb^d$ with peak
amplitude $a_i$:
\begin{equation}\label{eq:source}
  S_\rho(\bx;\bz)
  \;=\; \sum_{i=1}^{m} a_i \,
  \exp\!\left(-\frac{\norm{\bx-\bc_i}^2}{\rho}\right).
\end{equation}
For $d=2$, write $\bc_i=(x_i,y_i)$ and collect the parameters in the control vector
\[
  \bz \;=\; \big(x_1,y_1,a_1,\ \dots,\ x_m,y_m,a_m\big) \in \Rbb^{3m},
\]
with the analogous ordering in $\Rbb^{4m}$ for $d=3$. Differentiating
\cref{eq:source} gives
\begin{align}
  \frac{\partial S_\rho}{\partial a_i} &=
  \exp\!\Big(-\tfrac{\norm{\bx-\bc_i}^2}{\rho}\Big)
  \;=:\; \psi_i(\bx), &
  \frac{\partial S_\rho}{\partial \bc_i} &=
  \frac{2 a_i}{\rho}\,(\bx-\bc_i)\,\psi_i(\bx),
  \label{eq:source-derivs}
\end{align}
which enter the gradient assembly of \Cref{sec:adjoint}.

\subsection{Observation operators}\label{sec:observations}

The concentration is observed at sensor locations
$\bx^{\mathrm{s}}_1,\dots,\bx^{\mathrm{s}}_{N_s}\in\overline{\Om}$, which may lie
in $\Omega$ or on its boundary $\Gamma$. The observation operator
$\Ccal$ maps a forward solution $u$ to its sensor time traces,
\begin{equation}\label{eq:obs-sensors}
  \Ccal\colon u \;\longmapsto\;
  \bigl[\,t\longmapsto
  \big(u(\bx^{\mathrm{s}}_1,t),\dots,u(\bx^{\mathrm{s}}_{N_s},t)\big)\bigr]
  \in \Zcal_{\mathrm{obs}},
  \qquad
  \Zcal_{\mathrm{obs}} \;=\; L^2\big(0,T;\Rbb^{N_s}\big),
\end{equation}
where $\Rbb^{N_s}$ carries the weighted inner product
$\inner{\bm{r}}{\bm{s}}_{W}=\bm{r}^{\top}W\bm{s}$ with $W$ symmetric positive
definite. The experiments reported here use equal weights, $W=I$.
We assume sufficient regularity of the data and solutions for these point
observations to be well defined and square integrable in time, see
\cite[Cor.~1.8]{guerand2019quantitative} for interior regularity.
On the reconstruction mesh (\Cref{sec:fem}), sensors coincide with mesh nodes
and $\Ccal$ selects their nodal values.

The noiseless synthetic data generated by a reference control $\bz^\star$ are
\begin{equation}\label{eq:data}
  \bd \;=\; \Ccal\,u(\bz^\star).
\end{equation}

\subsection{Inverse problem}\label{sec:inverse}

The data $\bd$ are fitted in the least-squares sense,
\begin{equation}\label{eq:objective}
  \Jcal(\bz)
  \;=\; \frac{\eta_1}{2}\,
  \big\lVert\, \Ccal\,u(\bz) - \bd \,\big\rVert_{\Zcal_{\mathrm{obs}}}^{2},
\end{equation}
where $\eta_1>0$ is a fixed scaling of the misfit.

The inverse problem is the bound-constrained minimization
\begin{equation}\label{eq:min-problem}
  \min_{\bz\in\Zcal}\ \Jcal(\bz),
  \qquad
  \Zcal \;=\; \prod_{i=1}^{m}
  \Big( B \times [A_{\min},A_{\max}] \Big),
\end{equation}
where $B\subset\Rbb^d$ is a rectangle containing $\Om$ and
$0<A_{\min}<A_{\max}$ are amplitude bounds. Optimization is performed over the region $B$, including building interiors, where the objective
remains defined since the center of the Gaussian only parametrizes the source function \eqref{eq:source}. The final source centers however which are returned by the optimizer, are checked to be inside the
fluid region $\bar{\Om}$.
\section{Numerical Method}\label{sec:reconstruction}

\subsection{Space-time discretization}\label{sec:fem}

Let $\{\phi_j\}_{j=1}^{N_h}$ be the continuous piecewise linear nodal basis on a
triangulation of $\Om$, and let $U(t)\in\Rbb^{N_h}$ collect the nodal values of
the approximate concentration. The Galerkin approximation of \cref{eq:pde} is
\begin{equation}\label{eq:semidiscrete}
  M\,\dot U(t) \;=\; \bb(\bz) \;-\; K\,U(t),
  \qquad U(0)=0,
\end{equation}
with mass matrix $M_{ij}=\int_\Om \phi_i\phi_j$, advection--diffusion matrix
$K_{ij}=\kappa\int_\Om \grad\phi_i\cdot\grad\phi_j
+\int_\Om \phi_i\,(\bv_h\cdot\grad\phi_j)$, where $\bv_h$ is the continuous
piecewise linear velocity field defined by its nodal values, and load vector
\begin{equation}\label{eq:load}
  \bb_j(\bz) \;=\; \int_\Om S_\rho(\bx;\bz)\,\phi_j(\bx)\,d\bx .
\end{equation}
Homogeneous Dirichlet conditions are imposed at the mesh nodes on $\Gam_D$. The
control enters only through the time-independent load vector \cref{eq:load}.

We replace $M$ by the lumped mass matrix $M_L=\operatorname{diag}(M\mathbf 1)$.
With $A=-M_L^{-1}K$ and $\bff(\bz)=M_L^{-1}\bb(\bz)$, \cref{eq:semidiscrete}
becomes $\dot U = A U + \bff(\bz)$, which we advance by the classical explicit
fourth-order Runge--Kutta method with uniform step $\Delta t$. Because $\bff$ is
constant in time, one step reads
\begin{equation}\label{eq:rk4-step}
  U^{n+1} \;=\; R(\Delta t A)\,U^{n} \;+\; \Delta t\,P(\Delta t A)\,\bff(\bz),
\end{equation}
with $U^0 = U(0) = 0$ and
\[
  R(s)=\sum_{p=0}^{4}\frac{s^{p}}{p!},
  \qquad
  P(s)=\sum_{p=0}^{3}\frac{s^{p}}{(p+1)!}.
\]
The value of $\Delta t$ and the remaining settings are given in
\Cref{sec:app1-geometry}.

Let $C$ denote the matrix representation of $\mathcal{C}$ and $W$ be the sensor weights as defined in
\Cref{sec:observations},

the discrete counterpart of our objective in \cref{eq:objective} is
\begin{equation}\label{eq:disc-objective}
  \Jcal_h(\bz)
  \;=\; \frac{\eta_1}{2}\sum_{n} \omega_n\,
  \big(C U^{n}-\bd^{\,n}\big)^{\!\top} W\, \big(C U^{n}-\bd^{\,n}\big),
  \qquad
  \omega_n=\Delta t \ \ (n\ge 1),
  \qquad
  \omega_0=0,
\end{equation}
that is, a rectangle rule in time with zero weight on the initial frame.

\subsection{Gradient Computation via Lagrangian}\label{sec:adjoint}

We obtain the discrete adjoint and the source gradient by the
Lagrangian approach for PDE-constrained optimization
\cite{HAntil_DPKouri_MDLacasse_DRidzal_2018a,hinze2009optimization}, applied to the discrete problem of \Cref{sec:fem}.

Let $F(U^{\,n},\bz)$ denote the right-hand side of \cref{eq:rk4-step}, so that
the forward constraints are $U^{\,n+1}=F(U^{\,n},\bz)$ for $n=0,\dots,N_t-1$,
with $U^{0}=0$, where $N_t$ is the number of time steps and data are recorded
at every step. With multipliers $\blam^{\,n+1}\in\Rbb^{N_h}$ for these
constraints, the Lagrangian is
\begin{equation}\label{eq:lagrangian}
  \Lcal\big(\{U^{\,n}\},\bz,\{\blam^{\,n}\}\big)
  \;=\; \Jcal_h\big(\{U^{\,n}\}\big)
  \;+\; \sum_{n=0}^{N_t-1}\big(\blam^{\,n+1}\big)^{\!\top}
        \Big(F(U^{\,n},\bz)-U^{\,n+1}\Big).
\end{equation}

Stationarity of $\Lcal$ with respect to the free states
$U^{\,1},\dots,U^{\,N_t}$ gives the adjoint forcing, terminal condition and
backward recursion
\begin{subequations}
\begin{align}
  \bg^{\,n} &= \eta_1\,C^{\top}W\big(C U^{n}-\bd^{\,n}\big),
  \label{eq:adj-forcing}\\
  \blam^{\,N_t} &= \omega_{N_t}\,\bg^{\,N_t},
  \label{eq:adj-terminal}\\
  \blam^{\,n} &= R(\Delta t A)^{\top}\blam^{\,n+1} \;+\; \omega_n\,\bg^{\,n},
  \qquad n=N_t-1,\dots,1 .
  \label{eq:adj-recursion}
\end{align}
\end{subequations}
Since the Dirichlet components of each $U^{\,n}$ are prescribed, differentiation
is with respect to the free state components only, so
\cref{eq:adj-terminal,eq:adj-recursion} hold on the free components, and the
multipliers are extended by zero at the Dirichlet nodes.

At states satisfying the forward constraints and multipliers satisfying
\cref{eq:adj-terminal,eq:adj-recursion}, the reduced gradient equals
$\partial\Lcal/\partial\bz$. The control enters $F$ only through the load
vector. With the Jacobian $B(\bz)=\partial\bb/\partial\bz\in\Rbb^{N_h\times (d+1)m}$
of the assembled load vector, $\partial F/\partial\bz=\Delta t\,P(\Delta t A)M_L^{-1}B(\bz)$
and
\begin{equation}\label{eq:reduced-gradient}
  \grad\Jcal_h(\bz)
  \;=\; \sum_{n=0}^{N_t-1}
        \Big(\frac{\partial F}{\partial\bz}\Big)^{\!\top}\blam^{\,n+1}
  \;=\; B(\bz)^{\top} M_L^{-1}\,\bsig,
\end{equation}
where
\[
  \bsig \;=\; \sum_{n=0}^{N_t-1}\Delta t\,P(\Delta t A)^{\top}\blam^{\,n+1}
\]
is accumulated during the backward sweep. The columns of $B$ are the load
vectors \cref{eq:load} of the derivatives \cref{eq:source-derivs}, assembled
with the same quadrature as $\bb$ and set to zero at the Dirichlet nodes.

The gradient thus requires one forward and one adjoint sweep, and the number of
PDE solves is independent of the number of source parameters. Taylor-remainder
tests in \Cref{sec:gradcheck} verify \cref{eq:reduced-gradient} numerically.

\subsection{Sensitivity-based initialization and amplitude fitting}\label{sec:sensinit}

We construct the initial control sequentially, placing one source at a time.
The adjoint sensitivity screens candidate locations, the amplitudes of all
placed sources are fitted jointly, and several promising partial configurations
are retained at each step. The best configuration found after $m$ sources
initializes the local optimization.

For sequences of observations $\bm{\phi}=(\bm{\phi}^{\,n})_n$ and
$\bm{\chi}=(\bm{\chi}^{\,n})_n$ we write
\begin{equation}\label{eq:obs-inner}
  \inner{\bm{\phi}}{\bm{\chi}}_h
  \;=\; \eta_1\sum_{n}\omega_n\,\big(\bm{\phi}^{\,n}\big)^{\!\top} W\,\bm{\chi}^{\,n},
  \qquad
  \norm{\bm{\phi}}_h^2=\inner{\bm{\phi}}{\bm{\phi}}_h ,
\end{equation}
with the weights of \cref{eq:disc-objective}, so that
$\Jcal_h(\bz)=\tfrac12\norm{CU(\bz)-\bd}_h^2$, where $CU(\bz)$ and $\bd$ denote
the sequences $(CU^{\,n})_n$ and $(\bd^{\,n})_n$. For a center $\bc\in\Rbb^d$ let
$\Phi(\bc)=(CU^{\,n})_n$ be the observed concentration at the sensors by a unit-amplitude Gaussian source
$\psi_{\bc}$ centered at $\bc$ (cf.\ \cref{eq:source-derivs}). By linearity of
the discrete forward problem in the load,
\begin{equation}\label{eq:unit-superposition}
  CU(\bz) \;=\; \sum_{i=1}^{m} a_i\,\Phi(\bc_i).
\end{equation}

Suppose $k-1$ sources have already been placed with $\bar\bz$ denoting that partial configuration and the corresponding residual $\bar\br= CU(\bar\bz)-\bd$, where $k=1,2,\ldots m$. By \cref{eq:unit-superposition},
adding a source of amplitude $a$ at $\bc$ gives exactly
\begin{equation}\label{eq:insertion-quadratic}
  \Jcal_h\big(\bar\bz\oplus(\bc,a)\big)
  \;=\; \Jcal_h(\bar\bz) \;+\; a\,G(\bc) \;+\; \tfrac12\,a^2\,\norm{\Phi(\bc)}_h^2 ,
\end{equation}
where
\begin{equation}\label{eq:insertion-score}
  G(\bc)
  \;=\; \frac{\partial}{\partial a}\Jcal_h\big(\bar\bz\oplus(\bc,a)\big)\Big|_{a=0}
  \;=\; \inner{\Phi(\bc)}{\bar\br}_h
  \;=\; \bb[\psi_{\bc}]^{\top} M_L^{-1}\bar\bsig
\end{equation}
where $\bar\bsig$ is defined in  \cref{eq:reduced-gradient} at $\bar\bz$
and $\bb[\psi_{\bc}]$ is the load vector \cref{eq:load} of $\psi_{\bc}$. One
forward and one adjoint solve at $\bar\bz$ therefore allow us to evaluate $G$ at all mesh nodes of the fluid domain. We then select candidate locations for the next source using the most negative values of $G$, since $G(\bc)<0$ means adding a source with sufficiently small amplitude $a>0$, at $\bc$ will decrease the objective.

\begin{figure}[tb]
  \centering
  \begin{minipage}[t]{0.39\textwidth}
    \centering
    \includegraphics[width=\linewidth,trim=3bp 20bp 12bp 31bp,clip]{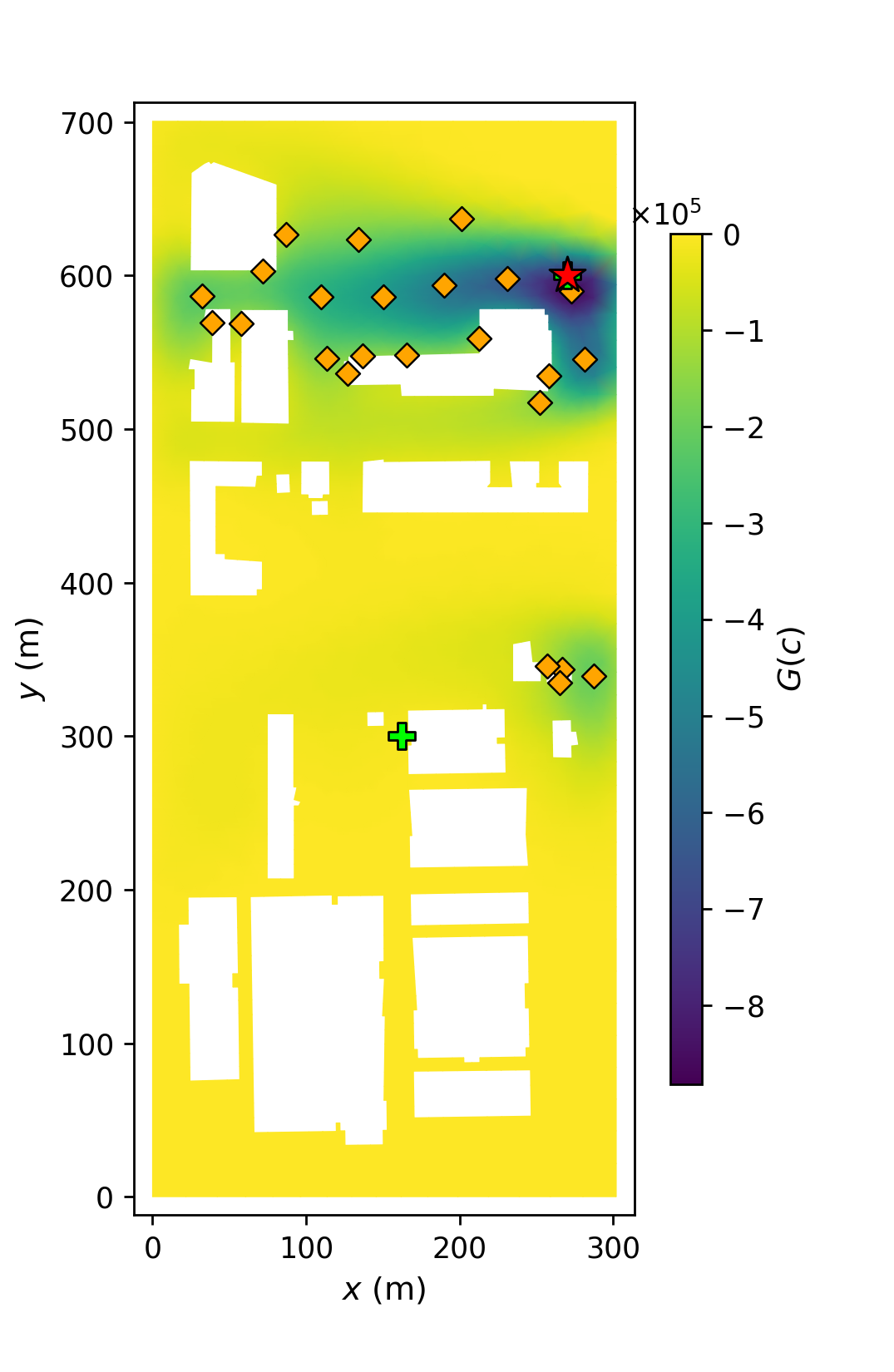}\\[-1pt]
    {\small (a) level $k=1$}
  \end{minipage}\hspace{0.02\textwidth}
  \begin{minipage}[t]{0.39\textwidth}
    \centering
    \includegraphics[width=\linewidth,trim=3bp 20bp 12bp 31bp,clip]{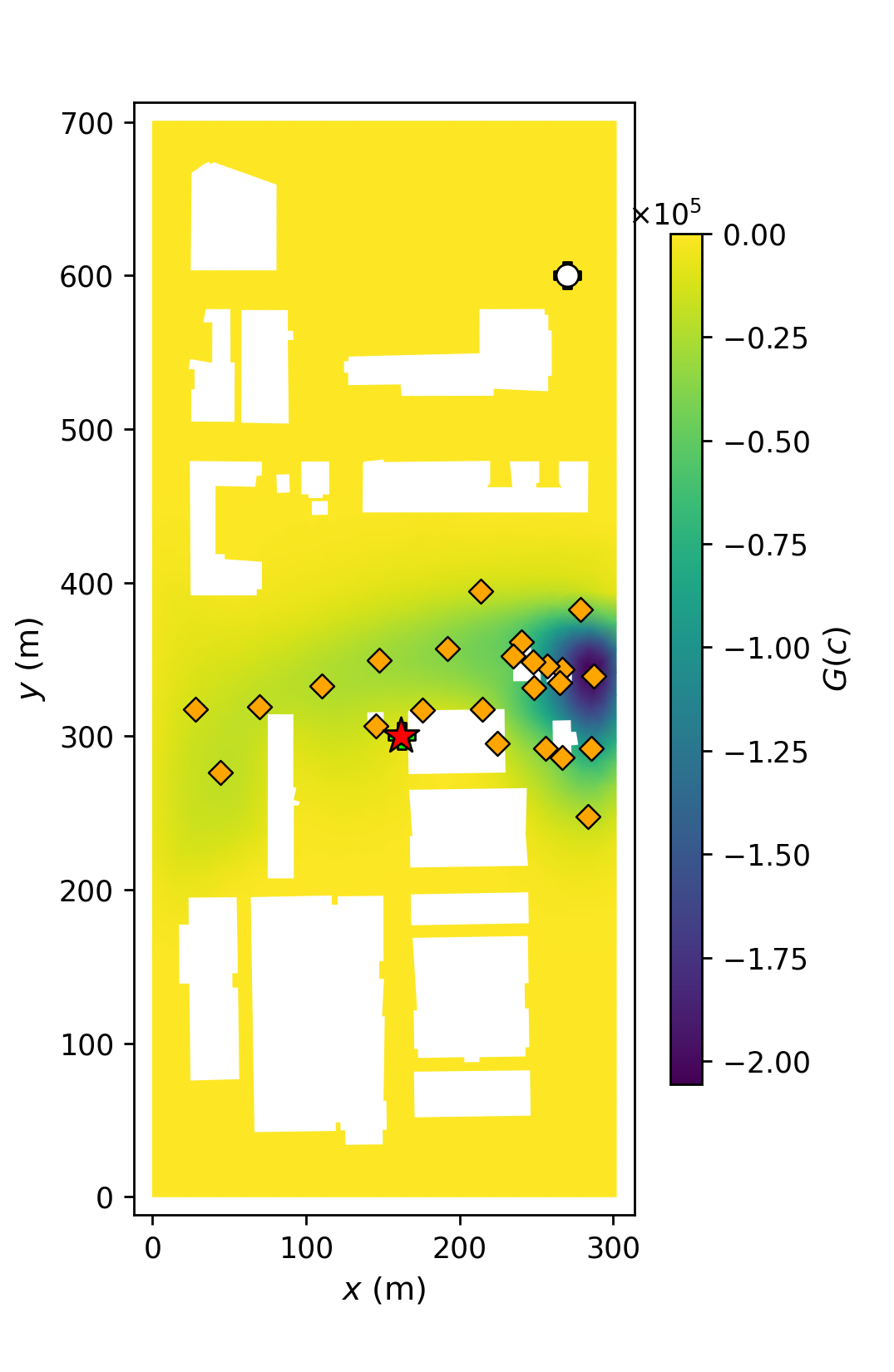}\\[-1pt]
    {\small (b) level $k=2$}
  \end{minipage}
  \caption{Sensitivity fields for configuration A with sensor layout L1
  (\Cref{sec:sensor-results}), (a) before placing the first source and
  (b) after placing one source. Orange diamonds mark screened candidates,
  the white circle the previously placed source, green crosses the reference sources,
  and red stars the refined initialization centers. Negative sensitivity identifies
  candidate locations, which are subsequently evaluated by exact objective changes and joint amplitude fitting. Axes in meters.}
  \label{fig:sensinit-screen}
\end{figure}

The sensitivity, however, only gives us information about change in objective due to addition of an infinitesimal amplitude source, but since $A_{\min}>0$, the actual amplitude
of the source need not be small enough to guarantee a decrease in the objective.
To address this we use the exact change in the objective obtained from \cref{eq:insertion-quadratic}:
\begin{equation}\label{eq:bounded-reduction}
  \begin{aligned}
    \Delta\Jcal(\bc,a) &= a\,G(\bc)+\tfrac12\,a^2\,\norm{\Phi(\bc)}_h^2.\\
  \end{aligned}
\end{equation}
In fact for a given candidate location $\bc$, the amplitude that minimizes this change over $[A_{\min}, A_{\max}]$ is given by:
\begin{equation}\label{eq:optimal-amplitude}
  a^\ast(\bc) = \min\Big(\max\Big(-\frac{G(\bc)}{\norm{\Phi(\bc)}_h^2},A_{\min}\Big),A_{\max}\Big).
\end{equation}
We rank the screened candidate locations by $\Delta\Jcal(\bc, a^\ast(\bc))$, with smaller values preferred.

The ranking above keeps the existing sources fixed and optimizes only the amplitude of the new source. For each of the best-ranked candidate locations,
we then refit all $k$ amplitudes jointly by solving:
\begin{equation}\label{eq:amp-qp}
  \hat{\bm{a}}
  \;\in\; \operatorname*{arg\,min}_{\bm{a}\in[A_{\min},A_{\max}]^k}\;
  \tfrac12\,\bm{a}^{\top}H\bm{a}-\bm{a}^{\top}\bm{h},
  \qquad
  H_{ij}=\inner{\Phi(\bc_i)}{\Phi(\bc_j)}_h,
  \quad
  h_i=\inner{\Phi(\bc_i)}{\bd}_h .
\end{equation}
Since $H$ is positive semidefinite, \cref{eq:amp-qp} is a convex quadratic
program, which we solve with OSQP \cite{stellato2020osqp}. We also refine the centers of the $k$ placed sources by minimizing the objective over the fluid domain, with the amplitudes fitted at each evaluation. To solve this optimization we use the derivative free Nelder--Mead simplex search \cite{nelder1965simplex}. The objective for this refinement is defined as
\[
  \widetilde\Jcal_h(\bc_1,\dots,\bc_k)
  \;:=\; \min_{\bm a\in[A_{\min},A_{\max}]^k}
  \Jcal_h(\bc_1,a_1,\dots,\bc_k,a_k).
\]

To avoid committing to a single configuration too early, we retain up to \(B\) configurations at each stage. Each retained configuration forms a branch that we extend by adding another source. This procedure, called a beam search, is summarized below.
\begin{enumerate}[label=(\roman*),leftmargin=2.2em,itemsep=1pt,topsep=3pt]
  \item Start with the empty configuration as the only branch. For
  $k=1,\dots,m$, process each retained branch by steps (ii)--(iv).
  \item For $k\ge2$, refine the $k-1$ placed centers by minimizing
  $\widetilde\Jcal_h$ with the Nelder--Mead simplex search.
  \item Compute one forward and one adjoint sweep at the branch's fitted
  control, giving $G$ by \cref{eq:insertion-score}, and screen $K$ candidates
  with the most negative $G$ among the mesh nodes of the fluid domain
  (\Cref{fig:sensinit-screen}).
  \item Rank the screened candidates by \cref{eq:bounded-reduction} at the optimal amplitudes. For each of
  the $B$ best, refit all $k$ amplitudes by \cref{eq:amp-qp} and evaluate the
  resulting configuration by its exact $\Jcal_h$. Of all expansions at level
  $k$, retain the $B$ with the smallest objective.
  \item After level $m$, refine all centers of each branch jointly by minimizing
  $\widetilde\Jcal_h$, and
  return the branch with the smallest $\Jcal_h$, with its refined centers and
  fitted amplitudes, as $\bz^{(0)}$.
\end{enumerate}
Further initialization rules and parameter settings are documented in the
code repository (see \Cref{app:repro}).

The selected configuration $\bz^{(0)}$ initializes the optimization of \cref{eq:min-problem} by \mbox{L-BFGS-B}
\cite{byrd1995lbfgsb}, which updates
centers and amplitudes jointly using the discrete gradient
\cref{eq:reduced-gradient}. After termination, we check that every center lies
in the closed fluid domain $\overline{\Om}$.

\section{Numerical Experiments}\label{sec:numerics}

\subsection{Experimental setup}\label{sec:app1-geometry}

The experiments in
\Cref{sec:sensor-results,sec:width-results,sec:five-results,sec:mesh-results}
use the urban domain shown in \Cref{fig:domain}, the hospital-room
experiment is described in \Cref{sec:room-results}.
For the urban flow problem, we prescribe inflow on the west and north
boundaries, outflow on the east and south boundaries, and no-slip
conditions on the building walls. These boundary portions are denoted
by $\Gam_{\mathrm{in}}$, $\Gam_{\mathrm{out}}$, and
$\Gam_{\mathrm{w}}$, respectively. The transport velocity $\bv$
in \cref{eq:pde} is obtained from the steady incompressible
Navier--Stokes equations, with kinematic pressure $p$ and constant
effective viscosity $\nu$:
\begin{equation}\label{eq:ns}
  \begin{aligned}
    (\bv\cdot\grad)\bv-\nu\,\Delta\bv+\grad p = \bm{0},\quad
      \dvg\bv &= 0 && \text{in } \Om,\\
    \bv &= \bv_\infty && \text{on } \Gam_{\mathrm{in}},\\
    \bv &= \bm{0} && \text{on } \Gam_{\mathrm{w}},\\
    (\nu\,\grad\bv-pI)\bn &= \bm{0}
  && \text{on } \Gam_{\mathrm{out}},
  \end{aligned}
\end{equation}
while the concentration satisfies \cref{eq:bc-dirichlet,eq:bc-neumann}. The
steady velocity is computed once per mesh with Taylor--Hood elements and a
Picard iteration.

The baseline mesh has $2795$ nodes and $4936$ triangles, and the baseline
parameters are listed in \Cref{tab:setup}, the source count $m$, the width
$\rho$ and the sensor layout are specified with each experiment. In these experiments, synthetic
noiseless observations are generated using a reference control, with the same discrete forward model and
parameters as the inversion. Since the source ordering is arbitrary due to the nature of the inversion process, we match the reconstructed sources to the reference sources by choosing the permutation $\pi$
that minimizes $\sum_i\norm{\hat\bc_{\pi(i)}-\bc_i^\star}$, a reconstruction
$\hat\bz$ is assessed by
\begin{equation}\label{eq:recovery-errors}
  e_{\bc} \;=\; \max_{1\le i\le m}\,\norm{\hat\bc_{\pi(i)}-\bc^\star_i},
  \qquad
  e_{a} \;=\; \max_{1\le i\le m}\,\abs{\hat a_{\pi(i)}-a^\star_i},
\end{equation}
where $e_{\bc}$ and $e_{a}$ denote the maximum matched center and amplitude errors, respectively.
We also report the final objective value $\Jcal_h(\hat\bz)$ and check that all the reconstructed centers lie in the fluid domain $\overline{\Om}$. The matched
center error for the initial control $\bz^{(0)}$ is denoted by $e_{\bc}^{(0)}$.

\begin{table}[tb]
  \centering
  \caption{Baseline parameters for the urban-domain experiments.}
  \label{tab:setup}
  \small
  \begin{tabular}{@{}lll@{}}
    \toprule
    Parameter & Symbol & Value\\
    \midrule
    Inflow velocity & $\bv_\infty$ & $(2.07,-0.36)\,\mathrm{m/s}$\\
    Effective viscosity & $\nu$ & $5\,\mathrm{m^2/s}$\\
    Concentration diffusivity & $\kappa$ & $10\,\mathrm{m^2/s}$\\
    Observation horizon & $T$ & $150\,\mathrm{s}$\\
    Baseline time step & $\Delta t$ & $0.1\,\mathrm{s}$\\
    Baseline source width & $\rho$ & $400\,\mathrm{m^2}$\\
    Objective weight & $\eta_1$ & $100$\\
    Amplitude bounds & $[A_{\min},A_{\max}]$ & $[0.1,2]$\\
    \bottomrule
  \end{tabular}
\end{table}

\subsection{Sensor placement and source recovery}\label{sec:sensor-results}

\begin{figure}[!t]
  \centering
  \includegraphics[width=\textwidth]{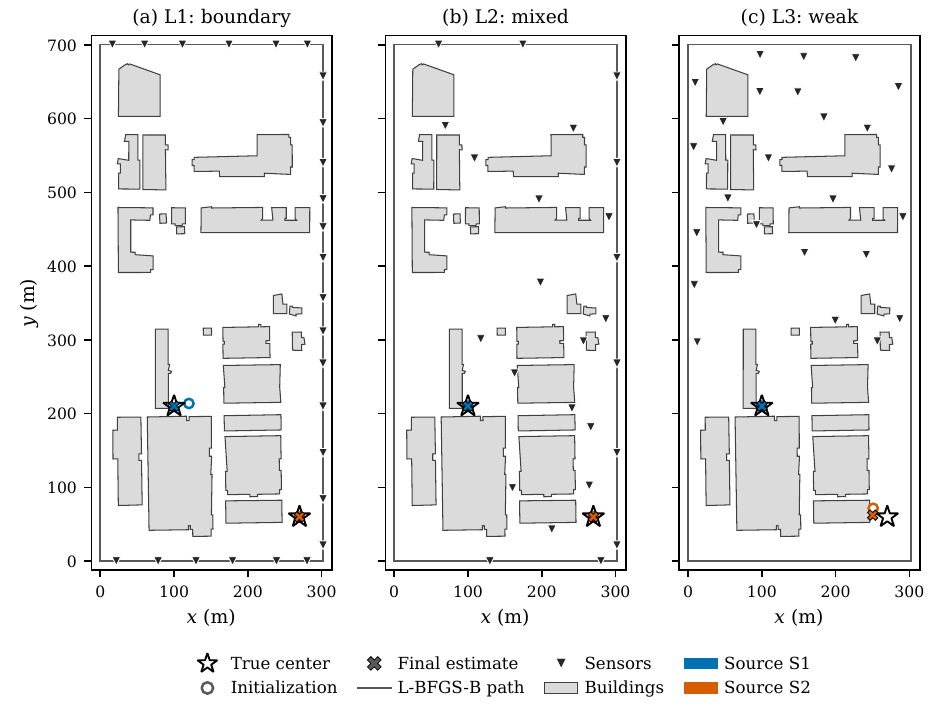}
  \caption{Configuration B with the three sensor layouts. Stars mark the true centers,
  circles the initial control $\bz^{(0)}$, crosses the final estimate, and lines the
  L-BFGS-B paths of the two centers.}
  \label{fig:sensor-layouts}
\end{figure}

We compare two source configurations, each with $m=2$ and entries $(x_i,y_i,a_i)$,
\[
  \text{A:}\ (162,300,1.40),\ (270,600,0.95),
  \qquad
  \text{B:}\ (100,210,1.30),\ (270,60,0.85),
\]
positions in meters, observed by three layouts of $25$ sensors each
(\Cref{fig:sensor-layouts}). Layout L1 places sensors only on the domain boundary. Layout L2 places sensors on the domain boundary, interior nodes in the streets and
building wakes. L3 is a deliberately weak placement of interior nodes
upstream of the sources or in location shielded by buildings where the concentration signals are expected to be weak. The nodes of L3
differ between A and B.

\begin{table}[!t]
  \centering
  \caption{Two-source recovery with three sensor layouts ($\rho=400\,\mathrm{m}^2$).
  $\Jcal_h(\bm 0)$ and $\Jcal_h$ are zero-source and final misfits.}
  \label{tab:sensor}
  \small
  \setlength{\tabcolsep}{5pt}
  \begin{tabular}{@{}llcccccc@{}}
    \toprule
    Config. & Layout & $\Jcal_h(\bm 0)$ & $e_{\bc}^{(0)}$ [m] & $e_{\bc}$ [m] & $e_a$
      & $\Jcal_h$ & Iterations\\
    \midrule
    A & L1 & $3.8{\cdot}10^{5}$ & $0.13$ & $1.1{\cdot}10^{-8}$ & $5.7{\cdot}10^{-10}$ & $3.2{\cdot}10^{-17}$ & $29$ \\
    A & L2 & $4.7{\cdot}10^{5}$ & $27$ & $2.0{\cdot}10^{-8}$ & $1.5{\cdot}10^{-9}$ & $4.6{\cdot}10^{-17}$ & $90$ \\
    A & L3 & $9.2$ & $265$ & $318$ & $0.61$ & $9.3{\cdot}10^{-8}$ & $150^{a}$ \\
    \midrule
    B & L1 & $5.6{\cdot}10^{5}$ & $20$ & $5.2{\cdot}10^{-8}$ & $1.5{\cdot}10^{-9}$ & $3.1{\cdot}10^{-17}$ & $32$ \\
    B & L2 & $1.1{\cdot}10^{6}$ & $0.31$ & $3.6{\cdot}10^{-9}$ & $1.8{\cdot}10^{-10}$ & $2.9{\cdot}10^{-16}$ & $31$ \\
    B & L3 & $5.1{\cdot}10^{2}$ & $22$ & $19.9$ & $0.16$ & $1.9{\cdot}10^{-10}$ & $42$ \\
    \bottomrule
  \end{tabular}

  \smallskip
  \parbox{0.92\textwidth}{\footnotesize $^{a}$Stopped at the iteration limit.}
\end{table}

With L1 and L2 both configurations are recovered accurately (\Cref{tab:sensor}).
With L3 the source errors are substantially larger although the final misfits
are small. In A--L3 the second source is missed, and in B--L3 it is misplaced
(\Cref{fig:sensor-layouts}). A small misfit alone therefore does not indicate
correct recovery when the sensors see little of the plumes. Sensor placement
also affects the optimization effort, as the iteration counts show.

\subsection{Dependence on prescribed source width}\label{sec:width-results}

Here we do a small study to investigate the dependence of the recovery on the prescribed source width especially as the sources become more and more localized. We prescribe the widths $\rho\in\{400,300,200,100,50\}\,\mathrm{m}^2$,
with the convention \cref{eq:source} in the B--L2 configuration. At each width the data are generated and
reconstructed separately, including the initialization, with the true centers and
peak amplitudes of B fixed.

\begin{table}[!t]
  \centering
  \caption{Recovery and computational work with varying source widths. F/A denotes forward/adjoint sweeps.}
  \label{tab:width}
  \small
  \setlength{\tabcolsep}{5pt}
  \begin{tabular}{@{}rccccccc@{}}
    \toprule
    & & & & & & \multicolumn{2}{c}{PDE solves (F/A)}\\
    \cmidrule(l){7-8}
    $\rho$ [m$^2$] & $e_{\bc}^{(0)}$ [m] & $e_{\bc}$ [m] & $e_a$ & $\Jcal_h$ & Iterations
      & Initialization & Post-initialization\\
    \midrule
    $400$ & $0.31$ & $3.6{\cdot}10^{-9}$ & $1.8{\cdot}10^{-10}$ & $2.9{\cdot}10^{-16}$ & $31$ & $395/3$ & $40/39$ \\
    $300$ & $0.19$ & $1.7{\cdot}10^{-9}$ & $4.4{\cdot}10^{-11}$ & $1.0{\cdot}10^{-17}$ & $30$ & $519/3$ & $38/37$ \\
    $200$ & $0.44$ & $7.1{\cdot}10^{-8}$ & $3.3{\cdot}10^{-9}$ & $9.4{\cdot}10^{-15}$ & $25$ & $524/3$ & $37/36$ \\
    $100$ & $0.86$ & $6.8{\cdot}10^{-9}$ & $8.3{\cdot}10^{-11}$ & $1.2{\cdot}10^{-16}$ & $26$ & $505/2$ & $36/34$ \\
    $50$ & $0.21$ & $8.9{\cdot}10^{-9}$ & $5.3{\cdot}10^{-10}$ & $1.2{\cdot}10^{-17}$ & $24$ & $493/2$ & $33/31$ \\
    \bottomrule
  \end{tabular}
\end{table}

At all five prescribed widths the centers and amplitudes are recovered
(\Cref{tab:width}). The initial center errors are below $0.9\,\mathrm{m}$, the
local optimization takes $24$ to $31$ iterations, and every final control is
feasible.

\subsection{Five-source reconstruction}\label{sec:five-results}

\begin{figure}[!t]
  \centering
  \includegraphics[width=0.94\textwidth]{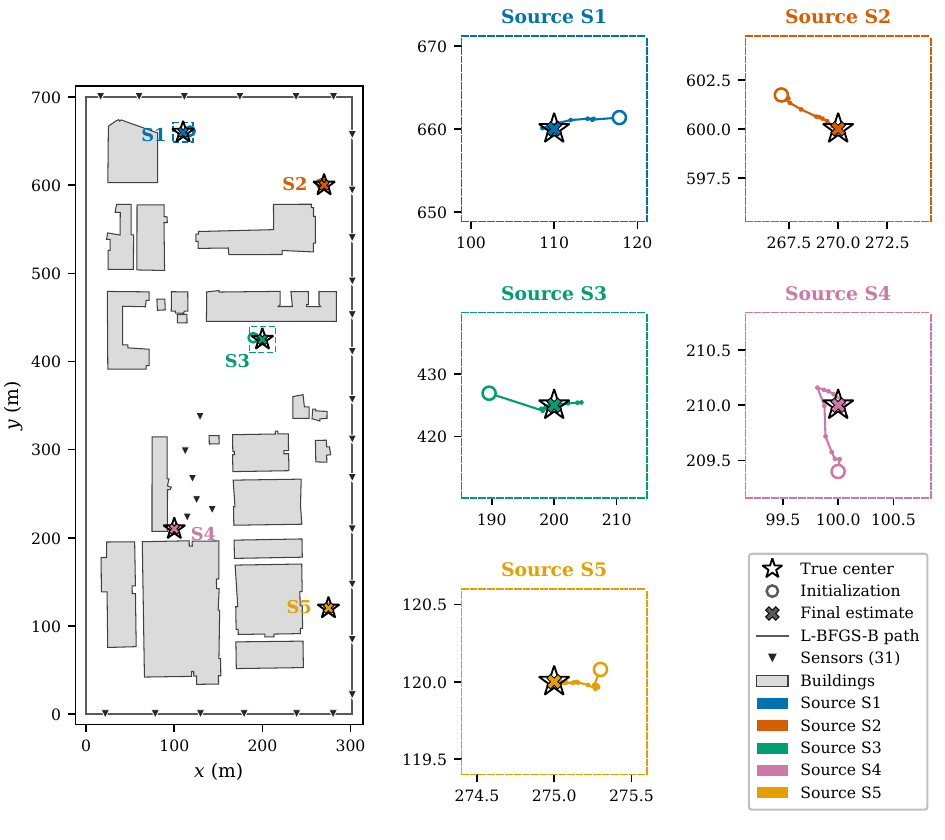}
  \caption{Five-source reconstruction with $31$ sensors. The left panel shows the whole domain, with
  dashed boxes marking the zoom windows. The right panels show the L-BFGS-B path of each center from
  the initial control (circle) to the final estimate (cross), and stars mark the true
  centers. Axes in meters.}
  \label{fig:five-source}
\end{figure}

The prescribed count is raised to $m=5$, with true sources
\[
  (110,660,0.90),\ (270,600,1.35),\ (200,425,0.70),\ (100,210,1.60),\ (275,120,1.10),
\]
and the remaining parameters of \Cref{tab:setup}. The $31$ sensors are the $25$
boundary nodes of L1 and six interior nodes (\Cref{fig:five-source}). The
initialization places all five centers within $10.6\,\mathrm{m}$ of the truth,
with amplitude errors up to $0.10$. From there L-BFGS-B reduces $\Jcal_h$ from
$8.4\times10^{2}$ to $7.8\times10^{-15}$ in $62$ iterations, with
$e_{\bc}=1.9\times10^{-8}\,\mathrm{m}$ and $e_a=1.9\times10^{-10}$, and all five
final centers are feasible.

We compare our sensitivity-based initialization with ten reproducible random
starts using the same L-BFGS-B solver (\Cref{tab:five-budget}). Centers are
sampled uniformly by area in the fluid region and amplitudes uniformly in
$[A_{\min},A_{\max}]$. The random starts share a budget of $3247$ forward and
adjoint sweeps equally, matching the total cost of our initialization and
refinement (\Cref{tab:cost}). For each run, we retain the feasible control with the lowest objective value within its budget.

\begin{table}[!t]
  \centering
  \caption{Five-source recovery with sensitivity-based initialization versus ten
  random starts under the same total PDE-sweep budget. Random-start objective and
  matched errors are for the best run (lowest objective).}
  \label{tab:five-budget}
  \small
  \setlength{\tabcolsep}{4pt}
  \begin{tabular}{@{}lccccccl@{}}
    \toprule
    & & & & \multicolumn{3}{c}{PDE sweeps} & \\
    \cmidrule(lr){5-7}
    Method & $\Jcal_h$ & $e_{\bc}$ [m] & $e_a$ & Forward & Adjoint & Total & Termination\\
    \midrule
    Sensitivity init.\ + L-BFGS-B & $7.8{\cdot}10^{-15}$ & $1.9{\cdot}10^{-8}$ & $1.9{\cdot}10^{-10}$ & $3153$ & $94$ & $3247$ & rel.\ reduction\\
    Random starts (best of 10) & $7.2{\cdot}10^{4}$ & $314$ & $1.0$ & $1629$ & $1612$ & $3241$ & budget (all 10)\\
    \bottomrule
  \end{tabular}
\end{table}

All ten runs reached their allocated budgets before satisfying the L-BFGS-B stopping criteria. The best of them reduced the objective to
$7.2\times10^{4}$, but three of its five matched centers are
$123$ to $314\,\mathrm{m}$ from the true ones. Within the allocated budget, the
random starts therefore did not achieve recovery comparable to that obtained
with the sensitivity-based initialization.

\subsection{Mesh independence of the local optimization and computational work}\label{sec:mesh-results}

We repeat the local optimization of A--L1 and B--L2 on the original mesh and on
two refined meshes with about twice and four times as many triangles
(\Cref{tab:mesh}). The sensors keep their physical coordinates, and on each mesh
the velocity is computed separately and the synthetic data are generated on
that mesh. All runs of a configuration start from the same physical initial
control, and all meshes use the common step $\Delta t=0.0125\,\mathrm{s}$
($N_t=12000$). The initialization is performed only on the
original mesh (\Cref{sec:sensor-results}).

\begin{table}[!t]
  \centering
  \caption{Local optimization on three meshes. PDE counts are
  forward/adjoint sweeps after initialization.}
  \label{tab:mesh}
  \small
  \setlength{\tabcolsep}{4.5pt}
  \begin{tabular}{@{}lrrcccccc@{}}
    \toprule
    & & & \multicolumn{3}{c}{A--L1} & \multicolumn{3}{c}{B--L2}\\
    \cmidrule(lr){4-6}\cmidrule(l){7-9}
    Mesh & Nodes & Triangles & Iter. & $e_{\bc}$ [m] & PDE solves & Iter. & $e_{\bc}$ [m] & PDE solves\\
    \midrule
    original & $2795$ & $4936$ & $22$ & $7.6{\cdot}10^{-10}$ & $31/30$ & $23$ & $1.9{\cdot}10^{-10}$ & $31/30$\\
    $2\times$ & $5639$ & $9975$ & $23$ & $5.5{\cdot}10^{-11}$ & $32/31$ & $26$ & $1.6{\cdot}10^{-10}$ & $35/33$\\
    $4\times$ & $10638$ & $19648$ & $23$ & $1.3{\cdot}10^{-10}$ & $32/31$ & $21$ & $2.6{\cdot}10^{-11}$ & $32/30$\\
    \bottomrule
  \end{tabular}
\end{table}

Increasing the mesh from $4936$ to $19648$ triangles produces no systematic
increase in optimization iteration or PDE solve counts. A--L1 requires $22$--$23$ iterations and B--L2
requires $21$--$26$, with similarly stable forward and adjoint solve counts. All
runs converge to feasible reconstructions with small source errors. These
results provide numerical evidence of mesh-independent iteration counts for the
local optimization over the tested refinement range.

We report computational cost as the number of forward and adjoint solves, each consisting of a full sweep over the time interval.
The initialization cost includes all solves required by the procedure in \Cref{sec:sensinit}.

\begin{table}[!t]
  \centering
  \caption{Initialization and local-optimization work on the original mesh
  ($\Delta t=0.1\,\mathrm{s}$).
  $m$ and $N_s$ denote source and sensor counts.}
  \label{tab:cost}
  \small
  \begin{tabular}{@{}lccccc@{}}
    \toprule
    Run & $m$ & $N_s$ & Initialization & Post-initialization & Iterations\\
    \midrule
    A--L1 (\Cref{tab:sensor}) & $2$ & $25$ & $482/2$ & $39/38$ & $29$\\
    B--L2 (\Cref{tab:sensor}) & $2$ & $25$ & $395/3$ & $40/39$ & $31$\\
    Five sources (\Cref{sec:five-results}) & $5$ & $31$ & $3069/12$ & $84/82$ & $62$\\
    \bottomrule
  \end{tabular}
\end{table}

\subsection{Source identification in a hospital room}\label{sec:room-results}

\begin{figure}[!t]
  \centering
  \begin{tabular}{@{}l@{}}
    \multicolumn{1}{c}{\sffamily\small (a) room, sensors and releases}\\[1pt]
    \includegraphics[width=0.80\textwidth]{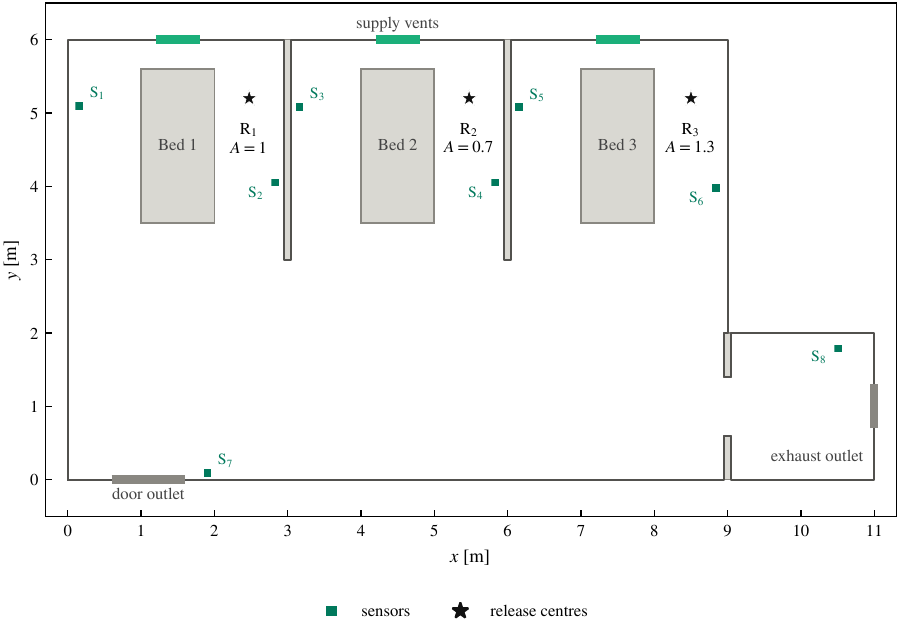}\\[6pt]
    \multicolumn{1}{c}{\sffamily\small (b) velocity \textbf{v}, speed $|$\textbf{v}$|$}\\[1pt]
    \includegraphics[width=0.811\textwidth]{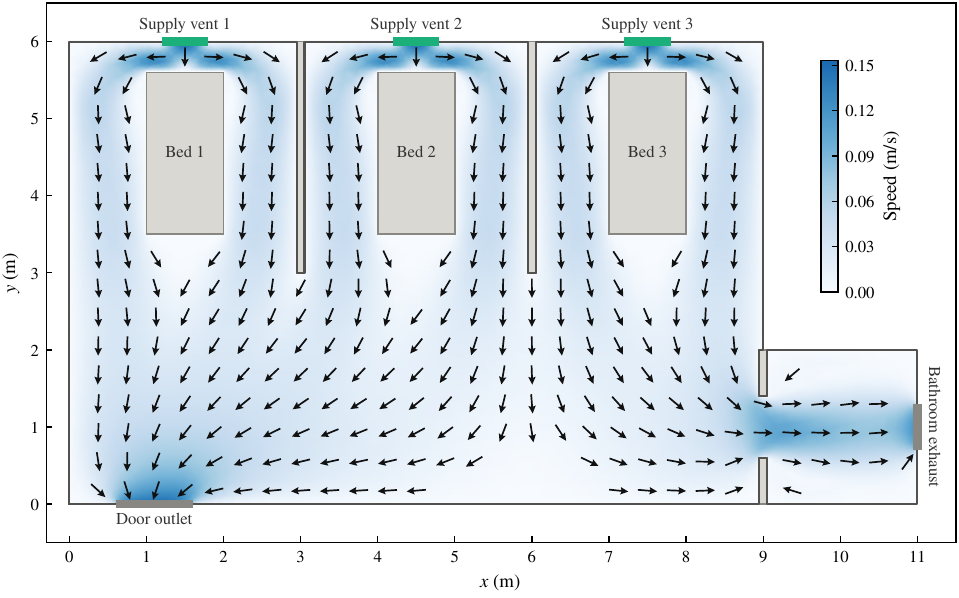}
  \end{tabular}
  \caption{Hospital room. (a) Supply vents (green, top wall), door and
  exhaust outlets (gray), solid beds and partitions, sensors
  S$_1$--S$_8$, and the possible release centers R$_1$--R$_3$ with their
  amplitudes. (b) Prescribed steady
  velocity $\bv$, with speed $\abs{\bv}$ in color and arrows indicating the
  flow direction. Axes in meters.}
  \label{fig:room-setup}
\end{figure}

We consider source identification in an idealized hospital room with three
bed bays, a shared aisle, and a bathroom annex (\Cref{fig:room-setup}).
Two bays contain stationary tracer sources, and we seek to recover their
locations and amplitudes from eight fixed sensors near the walls.
Beds and partitions are treated as solid obstacles.

The ventilation velocity satisfies \cref{eq:ns}, with downward parabolic
inflow profiles at the three supply vents, natural outflow conditions at
the door and bathroom exhaust, and no-slip conditions on solid boundaries.
The concentration satisfies \cref{eq:pde,eq:ic,eq:bc-dirichlet,eq:bc-neumann},
with $\Gam_D$ consisting of the supply vents. The numerical parameters
are listed in \Cref{tab:room-setup}.

We specify one possible reference source beside the head of each bed and
consider the three possible pairs, denoted by cases 12, 13, and 23.
In each reconstruction, the number of sources is prescribed as $m=2$.
All cases use the same eight sensors at reconstruction-mesh nodes near
the walls.

We generate synthetic observations on a fine mesh and perform the
reconstruction on a coarser mesh, computing the velocity separately on
each. The fine-mesh concentration is interpolated at the sensor locations.
Each case is reconstructed using both noiseless observations and
observations perturbed by independent, zero-mean Gaussian noise.
The noise standard deviation is $1\%$ of the root-mean-square value of
the noiseless observations over all sensors and observation times.
We use one fixed noise realization per case. All six runs use the
initialization of \Cref{sec:sensinit} followed by optimization using L-BFGS-B.

\begin{table}[!t]
  \centering
  \caption{Parameters for the hospital-room experiments.}
  \label{tab:room-setup}
  \small
  \begin{tabular}{@{}ll@{}}
    \toprule
    Parameter & Value\\
    \midrule
    Mean inlet speed & $0.1\,\mathrm{m/s}$\\
    Effective viscosity $\nu$ & $2.3244\times10^{-3}\,\mathrm{m^2/s}$\\
    Concentration diffusivity $\kappa$ & $10^{-2}\,\mathrm{m^2/s}$\\
    Source width $\rho$ & $0.04\,\mathrm{m^2}$\\
    Observation horizon $T$ & $300\,\mathrm{s}$\\
    Amplitude bounds $[A_{\min},A_{\max}]$ & $[0.1,2]$\\
    Objective weights & $\eta_1=1$, $W=I$\\
    Data mesh (nodes / triangles) & $15231\,/\,28772$\\
    Reconstruction mesh (nodes / triangles) & $4381\,/\,7887$\\
    Time step (data / reconstruction) & $0.0025\,/\,0.015\,\mathrm{s}$\\
    Observation interval & $0.015\,\mathrm{s}$\\
    \bottomrule
  \end{tabular}
\end{table}

\begin{figure}[!t]
  \centering
  \includegraphics[width=\textwidth]{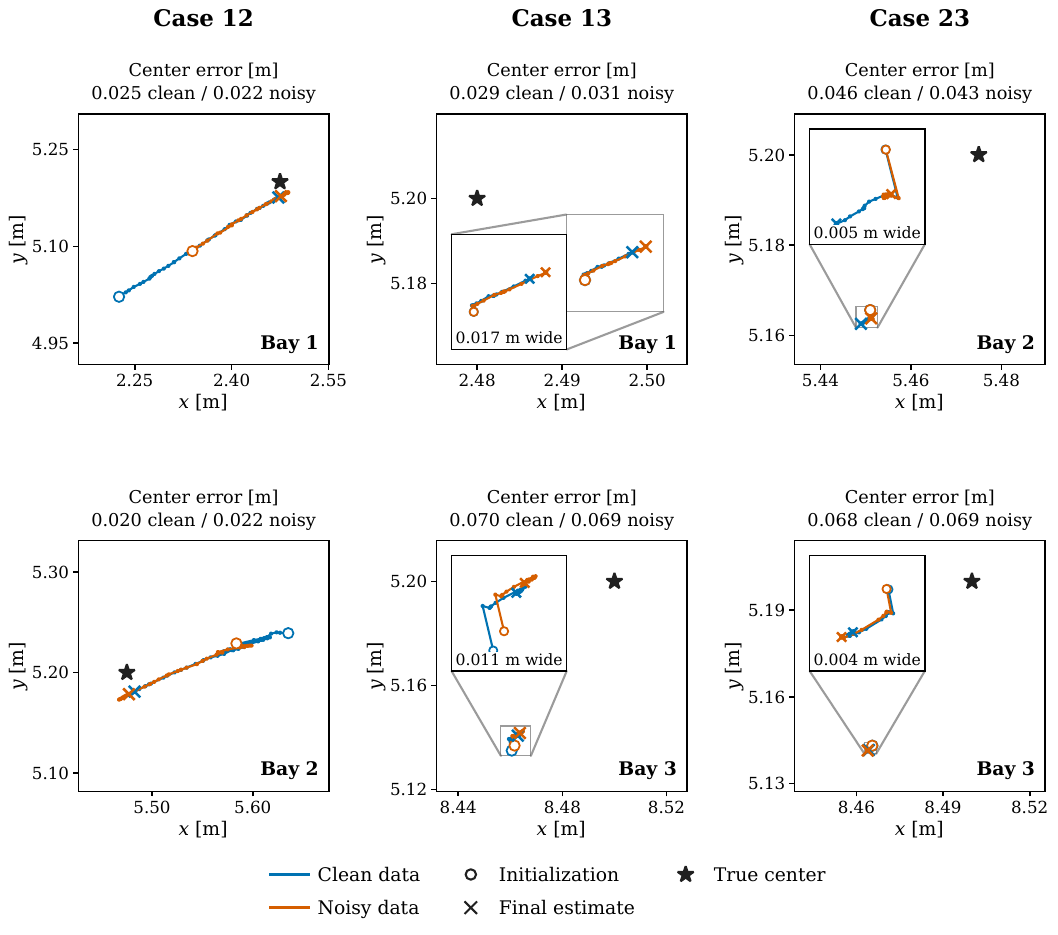}
  \caption{Hospital-room reconstructions for cases 12, 13 and 23 (columns),
  with each panel labeled by bay. Circles mark the initialization, lines the
  L-BFGS-B iterates, crosses the final estimates and stars the true centers
  for clean (blue) and noisy (orange) data. Matched center errors are shown
  above each panel. Scales differ between panels, and insets magnify short paths
  and state their width in meters. Axes in meters.}
  \label{fig:room-recon}
\end{figure}

All six reconstructions correctly identify the two bays containing the
sources (\Cref{fig:room-recon}). The initialization places every center
within $0.31\,\mathrm{m}$ of its reference location, and L-BFGS-B satisfies
its stopping criteria after $21$--$62$ iterations. Across the noiseless
and noisy runs, the maximum center errors are $0.025$, $0.070$, and
$0.069\,\mathrm{m}$ for cases 12, 13, and 23, respectively.
The amplitude errors are at most $0.018$, and all reconstructed centers
lie in the fluid domain.
Adding noise changes the estimated centers by less than $7\,\mathrm{mm}$.
For the noisy runs, the final misfit exceeds the objective contribution
of the added noise by less than $3\%$.

\section{Conclusions}\label{sec:conclusions}

We presented a sensitivity-based initialization for recovering the
locations and amplitudes of a prescribed number of Gaussian sources
in an advection--diffusion model. The method uses adjoint sensitivities
to select candidate locations, together with joint amplitude fitting
and center refinement, to construct an initial guess for local
optimization.
The urban experiments show accurate recovery for the tested source
widths and configurations when the sensors adequately observe the
plumes. In the five-source example, the proposed initialization
achieved more accurate recovery than ten random starts under a
comparable total computational budget. Weak sensor layouts, however,
produced inaccurate source estimates despite small observation
misfits. The local optimization also required similar iteration
counts across the tested mesh refinements. In the hospital-room
experiments, all six reconstructions identified the bays containing
the sources using eight sensors, with observations generated on a
finer mesh and with or without added noise.
These results support the proposed initialization for the configurations
considered here. Further work will examine its reliability over a
broader range of source configurations, sensor layouts and noise
levels and extend the method to three-dimensional domains.

\section*{Ethics Statement}

The authors have nothing to report.

\appendix
\crefalias{section}{appendix}

\section{Gradient verification}\label{sec:gradcheck}

We check the discrete adjoint gradient using a Taylor test.
For a control $\bz$ and a perturbation direction $\bm{q}$, define
\begin{equation}\label{eq:taylor-remainders}
  E_0(\varepsilon)
  = \bigl\lvert\Jcal_h(\bz+\varepsilon\bm{q})-\Jcal_h(\bz)\bigr\rvert,
  \qquad
  E_1(\varepsilon)
  = \bigl\lvert\Jcal_h(\bz+\varepsilon\bm{q})-\Jcal_h(\bz)
    -\varepsilon\,\grad\Jcal_h(\bz)^{\top}\bm{q}\bigr\rvert ,
\end{equation}
For a correct gradient, subtracting the linear term leaves a
remainder $E_1(\varepsilon)$ of order $\varepsilon^2$.
The uncorrected difference $E_0(\varepsilon)$ is of order
$\varepsilon$ when
$\grad\Jcal_h(\bz)^{\top}\bm{q}\neq0$.

\begin{figure}[!htb]
  \centering
  \includegraphics[width=\textwidth]{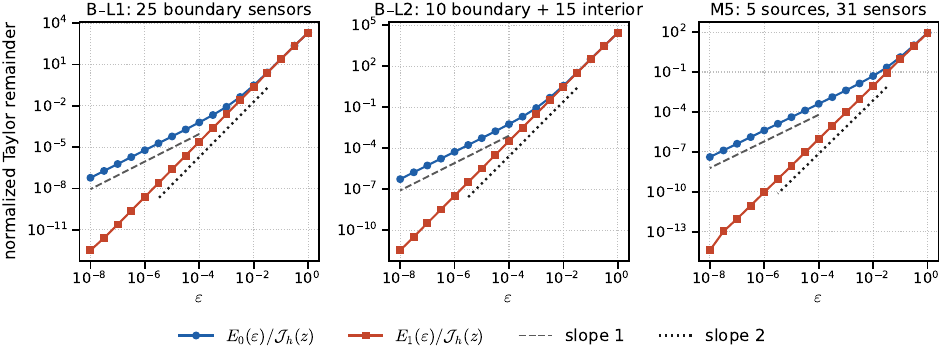}
  \caption{Normalized Taylor remainders}
  \label{fig:taylor}
\end{figure}

We test configurations B--L1 and B--L2 from
\Cref{sec:sensor-results} and the five-source configuration from
\Cref{sec:five-results}, using the settings of each experiment.
Each test starts from the initial control supplied to L-BFGS-B,
with a scaled random direction that perturbs both source centers
and amplitudes. We evaluate the objective and gradient used by
the optimization code in physical control coordinates, with
$\varepsilon=10^{-k/2}$ for $k=0,\dots,16$.
The controls, perturbation directions, and random seeds are
recorded as described in \Cref{app:repro}.
\Cref{fig:taylor} shows the remainders divided by $\Jcal_h(\bz)$.
All three tests show the expected second-order decay of $E_1$,
with fitted slopes of $1.989$, $1.996$, and $1.995$.
Deviations occur at the largest perturbations, where higher-order
terms matter, and at the smallest perturbations, where rounding
errors become significant. The uncorrected difference $E_0$
shows first-order decay for sufficiently small perturbations.

The initial controls already have jointly fitted amplitudes,
so their amplitude derivatives are nearly zero. To check these
components separately, we also test perturbations in the
amplitudes alone at the first L-BFGS-B iterates, where these
derivatives are nonzero. These tests give second-order slopes
between $1.997$ and $2.001$.

\section{Code and reproducibility}\label{app:repro}

The implementation is publicly available at
\begin{center}
  \url{https://github.com/Animesh-math/advdiff-source-inversion}.
\end{center}
The README
files describe the installation, the driver \texttt{run\_optimization.py} for
the Navy Yard domain and its options,
the generation of the mesh and of the Navier--Stokes velocity, the sensor-layout
comparison of \Cref{sec:sensor-results}, whose layouts are defined in
\texttt{sensor\_layout\_prepare.py}, and the Taylor-test scripts. The
experiments were run with development versions of this code. Their exact
commands, configurations and outputs, including the controls, directions and
seeds of the tests in \Cref{sec:gradcheck}, are kept in saved run records that
are not part of the repository.

Settings not stated in \Cref{sec:numerics} are as follows. The source centers
are bounded by the rectangle $B=[0,302.0]\times[0,700.5]\,\mathrm{m}$. The
initialization keeps $K=24$ screened candidates and up to three branches per
level. L-BFGS-B uses a relative-reduction tolerance of $10^{-14}$ and a
projected-gradient tolerance of $10^{-9}$, with at most $150$ iterations in
\Cref{sec:sensor-results}, $500$ in \Cref{sec:width-results} for
$\rho<400\,\mathrm{m}^2$ and in \Cref{sec:five-results}, and $200$ in
\Cref{sec:mesh-results,sec:room-results}. In \Cref{sec:room-results}, the
centers are bounded by $B=[0,11]\times[0,6]\,\mathrm{m}$, and the
length-dependent tolerances of the initialization are rescaled to the room.

\bibliographystyle{amsplain}
\bibliography{references}

\end{document}